\documentclass[12pt,a4paper,reqno]{amsart}
\usepackage[top=30mm,bottom=25mm,left=28mm,right=28mm]{geometry}
\usepackage{lmodern}
\usepackage{amsfonts}
\usepackage{hyperref}
\usepackage{amssymb}
\usepackage{amsmath}
\usepackage{amsthm}
\usepackage{enumerate}
\usepackage{graphicx}
\usepackage{color}
\usepackage{cite}
\usepackage{mathtools}

\allowdisplaybreaks[2]
\makeatletter
\@namedef{subjclassname@2020}{\textup{2020} Mathematics Subject Classification}
\makeatother

\theoremstyle{plain}
\newtheorem{defi}{Definition}[section]
\newtheorem{theorem}[defi]{Theorem}
\newtheorem{corollary}[defi]{Corollary}
\newtheorem{lemma}[defi]{Lemma}
\newtheorem{proposition}[defi]{Proposition}

\theoremstyle{definition}

\newcommand{\R}{\mathbb R}
\newcommand{\N}{\mathbb N}
\newcommand{\Z}{\mathbb Z}

\newcommand{\G}{\mathbb G}
\newcommand{\one}{\mathbf 1}
\newcommand{\cZ}{\mathcal Z}
\newcommand{\cH}{\mathcal H}

\newcommand{\Span}{\operatorname{span}}
\newcommand{\dist}{\operatorname{dist}}
\newcommand{\dq}{\operatorname{den}_q}
\newcommand{\diag}{\operatorname{diag}}

\numberwithin{equation}{section}

\begin{document}
\title[Spectrality of three-dimensional Sierpinski measures]
{Spectrality of three-dimensional Sierpinski measures}

\author{Jing-Cheng Liu}
\author{{Hai-Xia Zhou}$^{~\mathbf{*}}$}

\address{Key Laboratory of Computing and Stochastic Mathematics (Ministry of Education),
School of Mathematics and Statistics, Hunan Normal University, Changsha, Hunan 410081, P.R. China}
\email{jcliu@hunnu.edu.cn}
\email{haixiazhou0305@163.com}

\date {}
\makeatletter
\@namedef{subjclassname@2020}{\textup{2020} Mathematics Subject Classification}
\makeatother
\thanks{The research is supported in part by the Hunan Provincial NSF (No. 2024JJ3023)\\
$^*$Corresponding author.}

\begin{abstract}
Let $\mu_{\rho,D}$ be the self-similar measure on $\R^3$ associated with the real expanding matrix $\rho I_3$ and the digit set $D=\{(0,0,0)^t,(1,0,0)^t,(0,1,0)^t,(0,0,1)^t\}$. We prove that $\mu_{\rho,D}$ is spectral if and only if $|\rho|=2p$ for some positive integer $p$. For necessity, we first show that $L^2(\mu_{\rho,D})$ admits an infinite orthogonal set of exponentials if and only if $|\rho|=(2p/q)^{1/m}$ for some positive integers $m,p,q$ with $\gcd(2p,q)=1$. Under spectrality, we use functions on the digit partitions to obtain a uniform positive lower bound for a sum of squared Fourier coefficients. We use this bound to show that the least such exponent $m$ is $1$. If $q>1$, a projected lattice cover and Fourier decay estimates imply that the same sum tends to zero as the digit level increases, contradicting the uniform lower bound. The sufficiency follows from the existence of a Hadamard triple.
\end{abstract}
\maketitle

\section{Introduction}\label{sec1}
Let $M\in M_{n}(\R)$ be an expanding real matrix (every eigenvalue of $M$ has modulus greater than $1$) and let $D\subset\Z^n$ be a finite digit set with cardinality $\#D$. Let $\{\tau_{d}(x)\}_{d\in D}$ be an iterated function system (IFS) defined by
\[
\tau_{d}(x)=M^{-1}(x+d),\quad x\in\R^n,\ d\in D.
\]
It is known \cite{Hutchison81} that there exists a unique probability measure $\mu$ such that
\begin{equation}\label{1.1}
\mu:=\mu_{M,D}=\frac{1}{\#D}\sum_{d\in D}\mu_{M,D}\circ\tau_{d}^{-1},
\end{equation}
which is supported on the attractor $T(M,D)$ of $\{\tau_{d}\}_{d\in D}$.

We say that $\mu$ is a spectral measure if there exists a countable set $\Lambda\subset\R^n$ such that $E(\Lambda)=\{e_\lambda:\lambda\in\Lambda\}$ forms an orthonormal basis of $L^2(\mu)$, where $e_\lambda(x)=e^{2\pi i\langle\lambda,x\rangle}$. The set $\Lambda$ is then called a spectrum of $\mu$. We also call $(\mu,\Lambda)$ a spectral pair. For the special case that the spectral measure is the restriction of the normalized Lebesgue measure on a bounded Borel subset $\Omega$, we call $\Omega$ a spectral set.

In the seminal paper \cite{Fuglede74}, Fuglede pioneered the study of spectral sets, and raised the conjecture that such sets are the class of translational tiles. The conjecture was subsequently disproved by Tao \cite{T04}, Matolcsi \cite{M05}, Kolountzakis and  Matolcsi \cite{KM06}; on the other hand, there are many positive results with additional assumptions on the underlying sets \cite{GL17,IKT03,LM22}.

The question of spectrality also arises for singular measures supported on fractal sets. In 1998, Jorgensen and Pedersen gave the first example of a singular spectral measure, and showed that the $k$th Cantor measure is a spectral measure if $k$ is even \cite{JP98}. This initiated an investigation of the spectral properties of self-similar measures, which also received a lot of attention. Among those, Hu and Lau \cite{HL08} made a start in studying the spectrality of Bernoulli convolution $\mu_{\rho}$ with $0<\rho<1$. They showed that $L^2(\mu_{\rho})$ contains an infinite orthogonal set of exponentials if and only if the contraction ratio $\rho$ is the $m$-th root of a fraction $p/q$, where $p$ is odd and $q$ is even. Later, Dai \cite{Dai12} further proved that the Bernoulli convolution $\mu_{\rho}$ is spectral if and only if $\rho=1/(2q)$ for some positive integer $q$. This was generalized to the $N$-Bernoulli convolutions \cite{DHL13,DHL14}.

In dimension two, Deng and Lau \cite{DL15} studied the Sierpinski-type self-similar measure $\mu_{\rho,D}$ associated with the expanding matrix $M=\rho I_2$ and the digit set $D=\{(0,0)^t,(1,0)^t,(0,1)^t\}$. They proved that $\mu_{\rho,D}$ is spectral if and only if $|\rho|=3p$ for some positive integer $p$. Dai, Fu and Yan \cite{DFY21} extended the result to the general real diagonal matrices $M=\diag\{b_1,b_2\}$ with $b_1,b_2>1$, and proved that $\mu_{M,D}$ is a spectral measure if and only if $3\mid b_i$ for $i=1,2$.

For the three-dimensional digit set $D=\{(0,0,0)^t,(1,0,0)^t,(0,1,0)^t,(0,0,1)^t\}$, Lu, Dong and Zhang \cite{LDZ19} and Wang \cite{Wang24} studied the existence of infinite orthogonal sets of exponentials for certain real expanding matrices. Li \cite{Li12,Li15} established conditions for spectrality and non-spectrality of $\mu_{M,D}$ when $M$ is a diagonal integer expanding matrix. For $M=\rho I_3$ with integer $\rho>1$, Dai, Fu and Yan \cite{DFY24} proved that $\mu_{\rho,D}$ is spectral if and only if $\rho\in 2\Z$.

In this paper, we extend this characterization to real expansion factors. Let
\begin{equation}\label{1.2}
M=\rho I_3, D=\left\{
\begin{pmatrix}0\\0\\0\end{pmatrix},
\begin{pmatrix}1\\0\\0\end{pmatrix},
\begin{pmatrix}0\\1\\0\end{pmatrix},
\begin{pmatrix}0\\0\\1\end{pmatrix}
\right\},
\end{equation}
where $|\rho|>1$. We call the unique probability measure $\mu_{\rho,D}$ satisfying \eqref{1.1} the Sierpinski measure associated with $\rho$ and $D$. Throughout this paper, $\N$ denotes the set of positive integers. Our main result is the following.

\begin{theorem}\label{thm1.1}
The measure $\mu_{\rho,D}$ is spectral if and only if $|\rho|=2p$ for some $p\in\N$.
\end{theorem}

If $\mu_{\rho,D}$ is spectral, then $L^2(\mu_{\rho,D})$ contains an infinite orthogonal set of exponential functions. The following characterization therefore gives a necessary condition on $\rho$ for spectrality. It follows from Wang's result \cite{Wang24} by taking $M=\rho I_3$. We give a direct proof using the one-dimensional Bernoulli convolution.

\begin{theorem}\label{thm1.2}
$L^2(\mu_{\rho,D})$ admits an infinite orthogonal set of exponentials if and only if $|\rho|=(2p/q)^{1/m}$ for some $m,p,q\in\N$ with $\gcd(2p,q)=1$.
\end{theorem}

The main difficulty in passing from Theorem~\ref{thm1.2} to Theorem~\ref{thm1.1} lies in the geometry of the Fourier zeros. For the planar digit set $\{(0,0)^t,(1,0)^t,(0,1)^t\}$, the mask has only two zeros modulo $\mathbb Z^2$. For the spatial digit set $D$, the mask zero set consists of the integer translates of three lines. The planar argument based on isolated zeros therefore does not apply directly.

To prove the necessity in Theorem~\ref{thm1.1}, we construct three functions at each digit level. The completeness of a spectrum gives a positive lower bound, independent of the level, for the sum of their squared Fourier coefficients over a subset of the spectrum. Using this lower bound, we first show that the least exponent $m$ in Theorem~\ref{thm1.2} is $1$, so $|\rho|=2p/q$ in lowest terms. We then rule out $q>1$ by showing that the same coefficient sum would tend to zero, contradicting the lower bound. Hence $q=1$ and $|\rho|=2p$ for $p\in\N$.

The paper is organized as follows. In Section~\ref{sec2}, we introduce the notation, recall the preliminary results, and prove Theorem~\ref{thm1.2}. In Section~\ref{sec3}, we construct  functions and use them to show that if $\mu_{\rho,D}$ is spectral, then $|\rho|=2p/q$ in lowest terms for some $p,q\in\mathbb{N}$. In Section~\ref{sec4}, we establish Fourier decay estimates and use them to obtain a criterion for the decay of the coefficient sums. In Section~\ref{sec5}, we use a projected lattice cover to group the relevant frequencies and estimate the corresponding coefficient sums. Finally, in Section~\ref{sec6}, we combine these results to prove Theorem~\ref{thm1.1}.

\section{Preliminaries}
\label{sec2}
Let $\mu$ be a probability measure on $\mathbb{R}^{n}$ with compact support. The Fourier transform of $\mu$ is defined by
\begin{equation*}
\hat{\mu}(\xi)=\int_{\mathbb{R}^{n}}e^{-2\pi i\langle x,\xi\rangle}d\mu(x).
\end{equation*}
Denote $\mathcal{Z}(\hat{\mu}):=\{\xi\in\mathbb{R}^n:\hat{\mu}(\xi)=0\}$ to be the zero set of $\hat{\mu}$. Then, for a discrete set $\Lambda\subset\mathbb{R}^{n}$, the orthogonality of $E(\Lambda)$ in $L^2(\mu)$ is equivalent to
\begin{equation}\label{2.1}
\Lambda-\Lambda\subset\mathcal{Z}(\hat{\mu})\cup\{0\}.
\end{equation}
We call $\Lambda$ satisfying \eqref{2.1} a \textit{bi-zero set} of $\mu$. As bi-zero sets (or spectra) are invariant under translation, we always assume that $\mathbf{0}\in\Lambda$ in this paper. Define
\begin{equation*}
Q_{\Lambda}(x)=\sum_{\lambda\in\Lambda}\vert\hat{\mu}(x+\lambda)\vert^2,\quad x\in\mathbb{R}^n.
\end{equation*}
We recall the following characterizations of bi-zero sets and spectra.
\begin{theorem}\cite{JP98}\label{thm2.1}
Let $\Lambda\subset\mathbb{R}^n$ be a countable set. Then\\
(i) $\Lambda$ is a bi-zero set of $\mu$ if and only if $Q_{\Lambda}(x)\leq 1$ for all $x\in\mathbb{R}^n$.\\
(ii) $\Lambda$ is a spectrum of $\mu$ if and only if $Q_{\Lambda}(x)=1$ for all $x\in\mathbb{R}^n$.\\
(iii) $Q_{\Lambda}(x)$ has an entire analytic extension to $\mathbb{C}^{n}$ if $\Lambda$ is a bi-zero set of $\mu$.
\end{theorem}

We now consider the Sierpinski measure $\mu_{\rho,D}$ associated with the pair $(M,D)$ in \eqref{1.2}. Write $\delta_D=\frac14\sum_{d\in D}\delta_d$ and $m_D=\widehat{\delta}_D$. Iterating the Fourier transform identity for $\mu_{\rho,D}$ gives
\begin{equation}\label{2.2}
\hat{\mu}_{\rho,D}(x)=\prod_{j=1}^{\infty}\hat{\delta}_{D}(\rho^{-j}x), \quad x=\begin{pmatrix} x_{1} \\ x_{2}\\ x_{3} \\ \end{pmatrix}\in\mathbb{R}^{3}.
\end{equation}
Since $m_D(-x)=\overline{m_D(x)}$, it follows from \eqref{2.2} that
\[
|\widehat{\mu}_{\rho,D}(x)|
=|\widehat{\mu}_{|\rho|,D}(x)|,\qquad x\in\R^3.
\]
Hence $\mu_{\rho,D}$ and $\mu_{|\rho|,D}$ have the same bi-zero sets and spectra by Theorem~\ref{thm2.1}. Thus we may assume $\rho>1$ in what follows.

A direct calculation shows that the zero set of $m_D(x)=\frac14(1+e^{-2\pi ix_1}+e^{-2\pi ix_2}+e^{-2\pi ix_3})$ is
\begin{equation}\label{2.3}
\mathcal Z(\widehat{\delta}_D)=B_1\cup B_2\cup B_3,
\end{equation}
where
\begin{align*}
&B_{1}=\left\{\begin{pmatrix} \frac{1}{2}+k_1 \\ a+k_2 \\ \frac{1}{2}+a+k_3 \\ \end{pmatrix}: a\in\mathbb{R}, k_1,k_2,k_3\in\mathbb{Z} \right\},\\
&B_{2}=\left\{\begin{pmatrix} \frac{1}{2}+a+k_1 \\ \frac{1}{2}+k_2 \\ a+k_3 \\ \end{pmatrix}: a\in\mathbb{R}, k_1,k_2,k_3\in\mathbb{Z} \right\},\\
&B_{3}=\left\{\begin{pmatrix} a+k_1 \\ \frac{1}{2}+a+k_2 \\ \frac{1}{2}+k_3 \\ \end{pmatrix}: a\in\mathbb{R}, k_1,k_2,k_3\in\mathbb{Z} \right\}.
\end{align*}
It follows from \eqref{2.2} that
\begin{equation}\label{2.4}
\mathcal{Z}(\hat{\mu}_{\rho,D})=\bigcup_{j=1}^{\infty}\rho^{j}\mathcal{Z}(\hat{\delta}_{D})=\bigcup_{j=1}^{\infty}\rho^{j}(B_1\cup B_2\cup B_3).
\end{equation}
Put $H=\Z+\frac12$. Then
\begin{align*}
 B_1&=\{x:x_1\in H,\ x_3-x_2\in H\},&P_1x&=(x_1,x_3-x_2),\\
 B_2&=\{x:x_2\in H,\ x_1-x_3\in H\},&P_2x&=(x_2,x_1-x_3),\\
 B_3&=\{x:x_3\in H,\ x_2-x_1\in H\},&P_3x&=(x_3,x_2-x_1).
\end{align*}
Thus $B_i=P_i^{-1}(H^2)$ and
\begin{equation}\label{2.5}
 \ker P_i=\R v_i,\qquad
 v_1=(0,1,1),\quad v_2=(1,0,1),\quad v_3=(1,1,0).
\end{equation}

We next use the zero set of \(\widehat{\mu}_{\rho,D}\) to show that if \(\mu_{\rho,D}\) admits an infinite orthogonal set, then some positive integer power of \(\rho\) is rational. The proof uses the one-dimensional Bernoulli convolution \(\mu_{\rho,2}\). For \(\rho>1\), the Bernoulli measure \(\mu_{\rho,2}\) is a self-similar measure on \(\mathbb R\) defined by
\begin{equation}\label{2.6}
\mu_{\rho,2}(\cdot)=\frac12\sum_{d=0}^{1}\mu_{\rho,2}(\rho(\cdot)-d).
\end{equation}
Taking Fourier transforms and iterating, we obtain
\begin{equation}\label{2.7}
\widehat{\mu}_{\rho,2}(t)
=\prod_{j\ge1}\frac{1+e^{-2\pi i \rho^{-j}t}}{2},
\qquad
\mathcal Z(\widehat{\mu}_{\rho,2})
=\bigcup_{j\ge1}\rho^j\frac{2\Z+1}{2}.
\end{equation}
For $t\in\mathbb R$, the product formulas \eqref{2.2} and \eqref{2.7} give
\[
\widehat{\mu}_{\rho,D}(t,t,0)
=\prod_{j\ge1}\frac{2+2e^{-2\pi i\rho^{-j}t}}{4}
=\widehat{\mu}_{\rho,2}(t).
\]
By symmetry, the same identity holds at $(t,0,t)$ and $(0,t,t)$.
\begin{lemma}\cite{Dai12}\cite{HL08}\label{lem2.2}
For $\rho>1$, let $\mu_{\rho,2}$ be the Bernoulli measure defined by \eqref{2.6}.\\
(i) The measure $\mu_{\rho,2}$ admits an infinite orthogonal set if and only if $\rho^m=\tfrac{2p}{q}$ for some $m,p,q\in\N$ with $\gcd(2p,q)=1$.\\
(ii) The measure $\mu_{\rho,2}$ is spectral if and only if $\rho=2k$ for some $k\in\N$.
\end{lemma}

Ramsey's theorem \cite{Ramsey30} will allow us to select an infinite subset whose pairwise differences all belong to one of the three zero families.

\begin{lemma}[Ramsey Theorem]\label{lem2.3}
Let $S$ be a countably infinite set, and let $S^{(k)}$ denote the set of all $k$-element subsets of $S$. For any splitting of $S^{(k)}$ into $r$ classes, there exists an infinite subset $\mathcal{T}\subset S$ such that $\mathcal{T}^{(k)}$ is contained in the same class.
\end{lemma}

\begin{proof}[Proof of Theorem~\ref{thm1.2}]
Let $\Lambda$ be an infinite orthogonal set and write $B_{i,j}=\rho^j B_i$. By \eqref{2.4} and Lemma~\ref{lem2.3}, there exist $i_0\in\{1,2,3\}$ and an infinite subset $\Lambda'\subset\Lambda$ such that
\[
(\Lambda'-\Lambda')\setminus\{0\}\subset\bigcup_{j\ge1}B_{i_0,j}.
\]
Without loss of generality, assume $i_0=1$. For $\lambda\in\Lambda'$, write $\lambda=(\lambda_1,\lambda_2,\lambda_3)^t$. Since the first coordinate of every element of $B_1$ belongs to $H$, we have $\lambda_1\ne\lambda'_1$ whenever $\lambda,\lambda'\in\Lambda'$ are distinct. Thus $\Gamma=\{\lambda_1:\lambda\in\Lambda'\}$ is infinite and
\[
 (\Gamma-\Gamma)\setminus\{0\}
 \subset\bigcup_{j\ge1}\rho^j\frac{2\Z+1}{2}
 =\cZ(\widehat\mu_{\rho,2}).
\]
By Lemma~\ref{lem2.2}, we obtain \(\rho^m=2p/q\) for some \(m,p,q\in\mathbb N\) with \(\gcd(2p,q)=1\).

Conversely, suppose that $\rho^m=2p/q$ for some $m,p,q\in\mathbb N$ with $\gcd(2p,q)=1$. By Lemma~\ref{lem2.2}, $\mu_{\rho,2}$ admits an infinite orthogonal set $\Gamma$. For any distinct $t,t'\in\Gamma$, the identity $\widehat{\mu}_{\rho,D}(t,t,0)=\widehat{\mu}_{\rho,2}(t)$ gives
\[
\widehat{\mu}_{\rho,D}(t-t',t-t',0)=\widehat{\mu}_{\rho,2}(t-t')=0.
\]
Hence $\{(t,t,0):t\in\Gamma\}$ is an infinite orthogonal set for $\mu_{\rho,D}$.
\end{proof}
In Theorem~\ref{thm1.2}, we may take $m$ to be the least positive integer such that $\rho^m\in\mathbb Q$. The monic minimal polynomial $f$ of $\rho$ over $\mathbb Q$ divides $t^m-\rho^m$, so its degree $d$ is at most $m$ and all its roots have modulus $\rho$. Hence $|f(0)|=\rho^d\in\mathbb Q$, and the minimality of $m$ gives $d=m$. Thus $f(t)=t^m-\rho^m$ and
\begin{equation}\label{2.8}
 1,\rho,\ldots,\rho^{m-1}
 \quad\text{are linearly independent over }\mathbb Q.
\end{equation}
In the next section, we use \eqref{2.8} to show that if \(\mu_{\rho,D}\) is spectral, then \(m=1\).

\section{A uniform lower bound and rationality of the expansion factor}\label{sec3}
In this section we show that spectrality of $\mu_{\rho,D}$ implies that $\rho$ is rational. We first use the cylinder partitions to derive formulas for truncated exponentials. Then we construct three functions at each digit level and use completeness to obtain a uniform lower bound for a sum of squared Fourier coefficients.

For $I=(d_1,\ldots,d_N)\in D^N$, write
\[
 \tau_I=\tau_{d_1}\circ\cdots\circ\tau_{d_N},\qquad
 t_I=\sum_{j=1}^N\rho^{-j}d_j,\qquad
 \eta_I=4^{-N}(\mu_{\rho,D}\circ\tau_I^{-1}).
\]
Then $\tau_I(x)=\rho^{-N}x+t_I$ and
\begin{equation}\label{3.1}
 \mu_{\rho,D}=\sum_{|I|=N}\eta_I,\qquad
 \eta_I=\sum_{d\in D}\eta_{Id}.
\end{equation}

Write $T=T(\rho I_3,D)=\operatorname{supp}\mu_{\rho,D}$, the attractor of the IFS. The following consequence of the no-overlap theorem identifies the component measures with restrictions of $\mu_{\rho,D}$ to the cylinders.

\begin{lemma}\label{lem3.1}
Suppose that $\mu_{\rho,D}$ is spectral and set $E_I=\tau_I(T)$ for each word $I$.
\begin{enumerate}
\item[\upshape(i)] The first-level cylinders have no overlap in measure:
\[
\mu_{\rho,D}\bigl(\tau_d(T)\cap\tau_{d'}(T)\bigr)=0\qquad(d,d'\in D,\ d\ne d').
\]
\item[\upshape(ii)] For each $N\ge1$, the cylinders $\{E_I:I\in D^N\}$ form a Borel partition of $T$ modulo $\mu_{\rho,D}$-null sets, and
\begin{equation}\label{3.2}
 \mu_{\rho,D}|_{E_I}=\eta_I,\qquad
 \mu_{\rho,D}(E_I)=4^{-N},\qquad
 E_I=\bigcup_{d\in D}E_{Id}.
\end{equation}
In particular, the measures $\eta_I$ at each level are pairwise mutually singular.
\end{enumerate}
\end{lemma}

\begin{proof}
For (i), apply the no-overlap theorem of Dutkay, Han, and Jorgensen \cite[Theorem~3.4]{DHJ09} with $R=\rho I_3$, digit set $D$, and weights $1/4$.

To prove (ii), we first derive a scaling identity for \(\mu_{\rho,D}\) and then use it to extend (i) to every level. Fix \(d\in D\). Since \(\mu_{\rho,D}=\sum_{d'\in D}\eta_{d'}\) and each \(\eta_{d'}\le\mu_{\rho,D}\) is supported on \(\tau_{d'}(T)\), (i) gives \(\mu_{\rho,D}|_{\tau_d(T)}=\eta_d\). Thus, for every Borel set \(A\subset T\),
\[
\mu_{\rho,D}(\tau_d(A))=\eta_d(\tau_d(A))=\tfrac14\mu_{\rho,D}(A).
\]
Iterating this identity gives \(\mu_{\rho,D}(\tau_J(A))=4^{-|J|}\mu_{\rho,D}(A)\) for every word \(J\).

Now let \(I,I'\in D^{N}\) be distinct words, with longest common prefix \(J\) and distinct next digits \(d,d'\). By the scaling identity and (i),
\[
\mu_{\rho,D}(E_I\cap E_{I'})
\le \mu_{\rho,D}\bigl(\tau_J(\tau_d(T)\cap\tau_{d'}(T))\bigr)
=4^{-|J|}\mu_{\rho,D}\bigl(\tau_d(T)\cap\tau_{d'}(T)\bigr)=0.
\]
Since the level-\(N\) cylinders cover \(T\), they form a partition modulo \(\mu_{\rho,D}\)-null sets. Restricting \eqref{3.1} to \(E_I\) now gives \(\mu_{\rho,D}|_{E_I}=\eta_I\), and hence \(\mu_{\rho,D}(E_I)=4^{-N}\). Finally, applying \(\tau_I\) to \(T=\bigcup_{d\in D}\tau_d(T)\) gives \(E_I=\bigcup_{d\in D}E_{Id}\).
\end{proof}

By Lemma~\ref{lem3.1}, \(\mu_{\rho,D}\)-almost every \(x\in T\) has a unique digit sequence \((d_j(x))_{j\ge1}\) such that \(x\in E_{(d_1(x),\ldots,d_N(x))}\) for every \(N\ge1\). The functions constant on the $N$th-level cylinders form the space
\begin{equation}\label{3.3}
 \cH_N=\Span\{\one_{E_I}:I\in D^N\},\qquad \dim\cH_N=4^N.
\end{equation}
Define the truncation
\[
 X_N(x)=\sum_{j=1}^N\rho^{-j}d_j(x)=t_I
 \qquad\text{for $\mu_{\rho,D}$-almost every }x\in E_I,
 \quad |I|=N.
\]
For such $x$, we have $x-X_N(x)\in\rho^{-N}T$. Since $T$ is bounded, $X_N(x)$ converges to $x$, and hence $x=\sum_{j\ge1}\rho^{-j}d_j(x)$ for $\mu_{\rho,D}$-almost every $x$.

Since each cylinder of length $N$ has measure $4^{-N}$, every function $F$ on $D^N$ satisfies
\begin{equation}\label{3.4}
 \int F(d_1,\ldots,d_N)\,d\mu_{\rho,D}
 =4^{-N}\sum_{(a_1,\ldots,a_N)\in D^N}F(a_1,\ldots,a_N).
\end{equation}
For $\lambda\in\R^3$, define the truncated exponential
\[
 e_\lambda^{(N)}(x)=e^{2\pi i\langle\lambda,X_N(x)\rangle}.
\]
By \eqref{3.2}, for $|I|=N$,
\[
 \langle\one_{E_I},e_\lambda\rangle
 =4^{-N}e^{-2\pi i\langle\lambda,t_I\rangle}\widehat{\mu}_{\rho,D}(\rho^{-N}\lambda),
 \qquad
 \langle\one_{E_I},e_\lambda^{(N)}\rangle
 =4^{-N}e^{-2\pi i\langle\lambda,t_I\rangle}.
\]
By linearity,
\begin{equation}\label{3.5}
 \langle f,e_\lambda\rangle
 =\langle f,e_\lambda^{(N)}\rangle\widehat{\mu}_{\rho,D}(\rho^{-N}\lambda),
 \qquad f\in\cH_N.
\end{equation}

Applying \eqref{3.4} and separating the sums over the $N$ digits gives
\begin{equation}\label{3.6}
 \langle e_\lambda^{(N)},e_{\lambda'}^{(N)}\rangle
 =\prod_{j=1}^N m_D\bigl(\rho^{-j}(\lambda'-\lambda)\bigr).
\end{equation}

To determine which coefficients vanish on each zero family and on their intersections, we represent the single-digit exponential \(d\mapsto e^{2\pi i\langle x,d\rangle}\) by its normalized value vector
\[
u(x)=\tfrac12\bigl(1,e^{2\pi ix_1},e^{2\pi ix_2},e^{2\pi ix_3}\bigr).
\]
We expand $u(x)$ in the following orthonormal basis of \(\mathbb C^4\):
\[
 \begin{aligned}
 \omega_0&=\tfrac12(1,1,1,1),&\omega_1&=\tfrac12(1,1,-1,-1),\\
 \omega_2&=\tfrac12(1,-1,1,-1),&\omega_3&=\tfrac12(1,-1,-1,1).
 \end{aligned}
\]
To describe the pairwise intersections, set
\[
 \ell_1=(0,\tfrac12,\tfrac12),\quad
 \ell_2=(\tfrac12,0,\tfrac12),\quad
 \ell_3=(\tfrac12,\tfrac12,0).
\]

\begin{lemma}\label{lem3.2}
Let $(i,j,k)$ be any permutation of $(1,2,3)$.
\begin{enumerate}
\item[\upshape(i)] If $x\in B_i$, then $u(x)\in \Span\{\omega_j,\omega_k\}$. If $x\in B_i\setminus(B_j\cup B_k)$, then both coefficients in this expansion are nonzero.
\item[\upshape(ii)] The pairwise intersections satisfy
\begin{equation}\label{3.7}
B_{j}\cap B_k=\ell_{i}+\mathbb{Z}^3=\{x\in\mathbb{R}^3:u(x)=\omega_i\}.
\end{equation}
In particular, $B_1\cap B_2\cap B_3=\emptyset$.
\end{enumerate}
\end{lemma}
\begin{proof}
By cyclic symmetry, it suffices to consider \(B_1\) in (i) and \(B_1\cap B_2\) in (ii). For $x\in B_1$, put $z=e^{2\pi ix_2}$. Then
\[
 u(x)=\tfrac12(1,-1,z,-z)
      =\frac{1+z}{2}\omega_2+\frac{1-z}{2}\omega_3.
\]
On \(B_1\), the condition \(z=-1\) is equivalent to \(x\in B_2\), and \(z=1\) is equivalent to \(x\in B_3\). Thus both coefficients are nonzero for \(x\in B_1\setminus(B_2\cup B_3)\), proving (i).\par
For (ii), \(x\in B_1\cap B_2\) precisely when \(x_1,x_2\in \tfrac12+ \mathbb Z\) and \(x_3\in\mathbb Z\). Hence
\[
B_1\cap B_2=\ell_3+\mathbb Z^3
=\{x\in\mathbb R^3:u(x)=\omega_3\}.
\]
Since \(x_3\in\mathbb Z+\tfrac12\) on \(B_3\), the triple intersection is empty.
\end{proof}

We now use the sign patterns of \(\omega_1,\omega_2,\omega_3\) to define functions on \(T\) that depend only on the \(k\)th digit. For $d\in D$ and $k\ge1$, put
\[
 E_{d,k}=\bigcup_{\substack{I=(a_1,\ldots,a_k)\in D^k\\a_k=d}}E_I.
\]
Thus $E_{d,k}$ is the set on which the $k$th digit equals $d$, up to a $\mu_{\rho,D}$-null set. For each $k$ these four sets partition $T$ modulo $\mu_{\rho,D}$-null sets. By Lemma~\ref{lem3.1}, each of the \(4^{k-1}\) cylinders in \(E_{d,k}\) has measure \(4^{-k}\), so \(\mu_{\rho,D}(E_{d,k})=1/4\).

For $i=1,2,3$, let $e_i$ denote the $i$th standard basis vector of $\R^3$ and set $\varepsilon_i(d)=(-1)^{v_i\cdot d}$. This sign is $1$ on $\{0,e_i\}$ and $-1$ on the other two digits.
Define
\begin{equation}\label{3.8}
 W_{i,k}
 =\sum_{d\in D}\varepsilon_i(d)\one_{E_{d,k}}
 =\one_{E_{0,k}}+\one_{E_{e_i,k}}
   -\sum_{d\in D\setminus\{0,e_i\}}\one_{E_{d,k}}.
\end{equation}
Thus $W_{i,k}(x)=\varepsilon_i(d_k(x))$ and
$|W_{i,k}(x)|=1$ for $\mu_{\rho,D}$-almost every $x$. Since $e_0=1$ and $\mu_{\rho,D}(E_{d,k})=\tfrac{1}{4}$ for each $d\in D$, the coefficient at frequency $0$ is
\begin{equation}\label{3.9}
\langle W_{i,k},e_{0}\rangle=\sum_{d\in D}\varepsilon_{i}(d)\mu_{\rho,D}(E_{d,k})=\tfrac{1}{4}\sum_{d\in D}\varepsilon_{i}(d)=0.
\end{equation}
For $k\ne h$, applying \eqref{3.4} with $N=\max\{k,h\}$ gives $\mu_{\rho,D}(E_{d,k}\cap E_{d',h})=1/16$ for all $d,d'\in D$. Therefore
\[
 \langle W_{i,k},W_{i,h}\rangle
 =\frac1{16}\sum_{d,d'\in D}\varepsilon_i(d)\varepsilon_i(d')
 =\left(\frac14\sum_{d\in D}\varepsilon_i(d)\right)^2=0.
\]
We have shown that
\begin{equation}\label{3.10}
 \int W_{i,k}\,d\mu_{\rho,D}=0,\qquad \|W_{i,k}\|_2=1,\qquad
 \langle W_{i,k},W_{i,h}\rangle=0\quad(k\ne h).
\end{equation}
For each fixed \(i\), Bessel's inequality implies that \(W_{i,k}\) converges weakly to \(0\) in \(L^2(\mu_{\rho,D})\) as \(k\to\infty\).

To compute the Fourier coefficients of $W_{i,k}$, observe that
\[
\tfrac{1}{4}\sum_{d\in D}\varepsilon_{i}(d)e^{-2\pi i\langle\xi,d\rangle}=\langle \omega_i,u(\xi)\rangle, \quad \xi\in\mathbb{R}^3.
\]
Since \(W_{i,k}(x)=\varepsilon_i(d_k(x))\), applying \eqref{3.4} to the first \(k\) digits gives
\[
\begin{aligned}
\langle W_{i,k},e_\lambda^{(k)}\rangle
&=\frac1{4^k}\sum_{(a_1,\ldots,a_k)\in D^k}\varepsilon_i(a_k)\prod_{j=1}^{k}e^{-2\pi i\langle\rho^{-j}\lambda,a_j\rangle}\\
&=\big\langle\omega_i,u(\rho^{-k}\lambda)\big\rangle\prod_{j=1}^{k-1}m_D(\rho^{-j}\lambda).
\end{aligned}
\]
As \(W_{i,k}\in\mathcal H_k\), formula \eqref{3.5} yields
\[
\langle W_{i,k},e_\lambda\rangle
=\langle W_{i,k},e_\lambda^{(k)}\rangle\,
  \widehat{\mu}_{\rho,D}(\rho^{-k}\lambda).
\]
Using \(\widehat{\mu}_{\rho,D}(\rho^{-k}\lambda)=\prod_{j>k}m_D(\rho^{-j}\lambda)\), we obtain
\begin{equation}\label{3.11}
\langle W_{i,k},e_\lambda\rangle
=\big\langle\omega_i,u(\rho^{-k}\lambda)\big\rangle
  \prod_{\substack{j\ge1\\j\ne k}}m_D(\rho^{-j}\lambda).
\end{equation}

Normalize a spectrum by translation so that $0\in\Lambda$, and put
\begin{equation}\label{3.12}
 \mathcal A_{r,k}=\Lambda\cap\rho^k(\ell_r+\Z^3),\quad
 \mathcal A_k=\bigcup_{r=1}^3\mathcal A_{r,k},\quad
 \mathcal A=\bigcup_{k\ge1}\mathcal A_k.
\end{equation}
These sets consist of elements of the spectrum at pairwise intersections of zero families at the same level. We now use completeness to obtain a positive lower bound for their contribution to the coefficient sums. The bound is uniform in the digit level and holds for every real $\rho>1$.

\begin{proposition}\label{pro3.3}
Let $\Lambda$ be a spectrum containing $0$ and let $k\ge1$.
\begin{enumerate}
\item[\upshape(i)] The sum over $\mathcal A_k$ satisfies
\begin{equation}\label{3.13}
 \sum_{r=1}^3\sum_{\lambda\in\mathcal A_k}
       |\langle W_{r,k},e_\lambda\rangle|^2\ge1.
\end{equation}
\item[\upshape(ii)] The same lower bound holds with $\mathcal A$
in place of $\mathcal A_k$.
\end{enumerate}
\end{proposition}
\begin{proof}
Fix $k\geq 1$. Let $\mathcal R_k$ be the closure in $L^2(\mu_{\rho,D})$ of the finite-digit functions that do not depend on the $k$th digit. For two such finite-digit functions $f,g$ and any functions $A,B$ on $D$, \eqref{3.4} gives
\begin{equation}\label{3.14}
 \langle A(d_k)f,B(d_k)g\rangle
 =\left(\frac14\sum_{d\in D}A(d)\overline{B(d)}\right)
   \langle f,g\rangle.
\end{equation}
Since $A(d_k)$ and $B(d_k)$ are bounded, \eqref{3.14} extends by $L^2$-approximation to all $f,g\in\mathcal{R}_k$. For each $\lambda\in\Lambda$, write
\begin{equation}\label{3.15}
 e_{\lambda}(x)=e^{2\pi i\rho^{-k}\langle\lambda,d_k(x) \rangle}g_{\lambda,k}(x), \quad g_{\lambda,k}(x)=e^{2\pi i\sum_{j\neq k}\rho^{-j}\langle\lambda,d_{j}(x)\rangle}.
\end{equation}
The normalized value vector of the first factor is $u(\rho^{-k}\lambda)$. Moreover, $g_{\lambda,k}\in\mathcal R_k$, as is seen by truncating the series $x-\rho^{-k}d_k(x)=\sum_{\substack{j\geq1\\j\ne k}}\rho^{-j}d_j(x)$.

Let
\[
 \Gamma_i=\{\lambda\in\Lambda:
 \rho^{-k}\lambda\in B_i\setminus\bigcup_{s\ne i}B_s\}.
\]
If $\lambda\in\Gamma_i$ and $\lambda'\in\Gamma_h$ with $i\ne h$, Lemma~\ref{lem3.2}(i) shows that $u(\rho^{-k}\lambda)$ and $u(\rho^{-k}\lambda')$ have exactly one common nonzero coordinate in the basis $\{\omega_0,\omega_1,\omega_2,\omega_3\}$. Thus $\langle u(\rho^{-k}\lambda), u(\rho^{-k}\lambda')\rangle\neq0$. By orthogonality and \eqref{3.14}--\eqref{3.15},
\[
 0=\langle e_\lambda,e_{\lambda'}\rangle
 =\langle u(\rho^{-k}\lambda),u(\rho^{-k}\lambda')\rangle
    \langle g_{\lambda,k},g_{\lambda',k}\rangle.
\]
Thus
\[
 \langle g_{\lambda,k},g_{\lambda',k}\rangle=0
 \quad(\lambda\in\Gamma_i,\ \lambda'\in\Gamma_h,\ i\ne h).
\]
Consequently the subspaces
\[
\mathcal V_i
=\overline{\operatorname{span}}\{g_{\lambda,k}:\lambda\in\Gamma_i\}
\]
are pairwise orthogonal. Let $q_i$ be the orthogonal projection of the constant function $1$ onto $\mathcal V_i$. Write $1=q_1+q_2+q_3+\left(1-\sum_{i=1}^{3}q_{i} \right)$. For each \(i\), both \(1-q_i\) and \(q_h\) with \(h\ne i\) are orthogonal to $\mathcal V_i$, so \(1-\sum_{i=1}^3q_i\) is orthogonal to $q_i$. The Pythagorean identity gives
\begin{equation}\label{3.16}
1=\|1\|_2^2
=\left\|1-\sum_{i=1}^3q_i\right\|_2^2
 +\sum_{i=1}^3\|q_i\|_2^2,
\qquad
\sum_{i=1}^3\|q_i\|_2^2\le1.
\end{equation}
Now fix $\lambda\in\Gamma_i$. By \eqref{3.14} and \eqref{3.15},
\begin{align*}
 \langle W_{r,k}(1-q_i),e_\lambda\rangle&=\langle\varepsilon_{r}(d_k)(1-q_i),e^{2\pi i\rho^{-k}\langle\lambda,d_k\rangle}g_{\lambda,k}\rangle\\
 &=\langle \omega_r, u(\rho^{-k}\lambda)\rangle \langle 1-q_i,g_{\lambda,k}\rangle.
\end{align*}
The last factor vanishes because $g_{\lambda,k}\in\mathcal{V}_{i}$ and $1-q_i\perp\mathcal V_i$. Hence
\[
\langle W_{r,k},e_\lambda\rangle
=\langle W_{r,k}q_i,e_\lambda\rangle.
\]
Since $|W_{r,k}|=1$, Bessel's inequality yields
\[
 \sum_{\lambda\in\Gamma_i}|\langle W_{r,k},e_\lambda\rangle|^2
 \le\|W_{r,k}q_i\|_2^2=\|q_i\|_2^2.
\]
By Lemma~\ref{lem3.2}(i) and \eqref{3.11}, $\langle W_{i,k},e_\lambda\rangle=0$ for every $\lambda\in\Gamma_i$. Thus only the two indices $r\ne i$ can contribute for each $i$. Summing the preceding estimate and using \eqref{3.16}, we obtain
\[
\sum_{i=1}^3\sum_{r=1}^3\sum_{\lambda\in\Gamma_i}
|\langle W_{r,k},e_\lambda\rangle|^2
\le 2\sum_{i=1}^3\|q_i\|_2^2\le2.
\]

For $\lambda\in\Lambda\setminus\{0\}$, orthogonality to $e_0$ and \eqref{2.4} give $m_D(\rho^{-j}\lambda)=0$ for some $j\ge1$. If $\langle W_{r,k},e_\lambda\rangle\ne0$, then \eqref{3.11} rules out every $j\ne k$. Hence $\lambda\in\mathcal A_k\cup\bigcup_{i=1}^3\Gamma_i$ by Lemma~\ref{lem3.2}. The frequency $0$ contributes zero by \eqref{3.10}. Parseval's identity and the preceding estimate now give
\[
\begin{aligned}
\sum_{r=1}^3\sum_{\lambda\in\mathcal A_k}|\langle W_{r,k},e_\lambda\rangle|^2
&=\sum_{r=1}^3\|W_{r,k}\|_2^2-\sum_{i=1}^3\sum_{r=1}^3\sum_{\lambda\in\Gamma_i}|\langle W_{r,k},e_\lambda\rangle|^2\\
&\ge 3-2=1.
\end{aligned}
\]
This proves (i), and (ii) follows from \(\mathcal A_k\subseteq\mathcal A\).
\end{proof}

We now apply this lower bound to exclude an irrational expansion factor.

\begin{proposition}\label{pro3.4}
If $\rho>1$ and $\mu_{\rho,D}$ is spectral, then
\[
 \rho=\frac{2p}{q},\qquad
 p,q\in\N,\qquad \gcd(2p,q)=1.
\]
\end{proposition}

\begin{proof}
Let $\Lambda$ be a spectrum of $\mu_{\rho,D}$, normalized so that $0\in\Lambda$. By Theorem~\ref{thm1.2}, there are positive integers $m,p,q$ such that $\rho^m=2p/q$ and $\gcd(2p,q)=1$, where $m$ is the least positive integer for which $\rho^m\in\mathbb Q$. Suppose, to the contrary, that $m\ge2$. For each \(i\in\{1,2,3\}\) and \(k\ge1\), Lemma~\ref{lem3.2} and \eqref{3.11} give
\begin{equation}\label{3.17}
\langle W_{i,k},e_{\lambda}\rangle=0\quad \text{for all } \lambda\in\bigcup_{j\ge1}\rho^jB_i.
\end{equation}
Indeed, if $\lambda\in\rho^jB_i$, then \(m_D(\rho^{-j}\lambda)=0\) when \(j\ne k\), while \(\langle\omega_i,u(\rho^{-k}\lambda)\rangle=0\) when \(j=k\).
Since $\mathcal{A}_{k}\backslash\mathcal{A}_{i,k}\subset\rho^{k}B_{i}$, \eqref{3.17} reduces the lower bound in Proposition \ref{pro3.3} to
\begin{equation}\label{3.18}
\sum_{i=1}^3 \sum_{\lambda\in\mathcal A_{i,k}}|\langle W_{i,k},e_{\lambda}\rangle|^2 \ge1.
\end{equation}

Next, we show that each inner sum in \eqref{3.18} is strictly less than $1$. Fix $i$ and $k$, and let $\kappa_k$ be the probability measure obtained by omitting the factors at levels $k$ and $k+1$ from the convolution defining $\mu_{\rho,D}$:
\[
 \kappa_k=\mathop{*}_{\substack{j\ge1\\j\notin\{k,k+1\}}}
              \delta_{\rho^{-j}D}.
\]
We first check that $\mathcal A_{i,k}$ is still orthogonal for $\kappa_k$. For distinct $\lambda,\lambda'\in\mathcal A_{i,k}$, write $\lambda-\lambda'=\rho^k z$ with $z\in\Z^3$. Then
\[
 0=\widehat{\mu}_{\rho,D}(\lambda-\lambda')
   =m_D(z)\,m_D(\rho^{-1}z)\,\widehat\kappa_k(\lambda-\lambda').
\]
Here $m_D(z)=1$. Since $m\ge2$, $\rho^{-1}$ is irrational, so no coordinate of $\rho^{-1}z$ belongs to $H$. Every point of $B_h$ has its $h$th coordinate in $H$, and hence $m_D(\rho^{-1}z)\ne0$. It follows that $\widehat\kappa_k(\lambda-\lambda')=0$. Applying Theorem \ref{thm2.1}(i) to $\kappa_k$ and $\mathcal{A}_{i,k}$ at $x=0$, we obtain
\[
 \sum_{\lambda\in\mathcal A_{i,k}}|\widehat\kappa_k(\lambda)|^2\le1.
\]
For $\lambda\in\mathcal A_{i,k}$, write $y=\rho^{-k}\lambda \in\ell_i+\Z^3$. By Lemma \ref{lem3.2}, $u(y)=\omega_i$, so $\langle \omega_i, u(y)\rangle=1$. Separating the $(k+1)$th factor in \eqref{3.11} therefore gives
\begin{equation}\label{3.19}
\langle W_{i,k},e_{\lambda}\rangle=m_D(\rho^{-1}y)\,\widehat\kappa_k(\lambda).
\end{equation}
Since $y$ has a nonzero rational coordinate and $\rho^{-1}$ is irrational, $\rho^{-1}y\notin\Z^3$. As $|m_D(\xi)|=1$ precisely when $\xi\in\Z^3$, we obtain
\begin{equation}\label{3.20}
 |m_D(\rho^{-1}y)|<1.
\end{equation}
Consequently,
\[
\sum_{\lambda\in\mathcal A_{i,k}}
|\langle W_{i,k},e_\lambda\rangle|^2
\le
\sum_{\lambda\in\mathcal A_{i,k}}
|\widehat\kappa_k(\lambda)|^2
\le1,
\]
where the first inequality is strict whenever the left-hand sum is positive. Thus
\begin{equation}\label{3.21}
\sum_{\lambda\in\mathcal{A}_{i,k}}|\langle W_{i,k},e_{\lambda}\rangle|^2<1\quad (i=1,2,3,\ k\geq 1).
\end{equation}

For each $k\ge1$, define
\[
 I_k=\{i\in\{1,2,3\}: \langle W_{i,k},e_{\lambda}\rangle\neq0 \text{ for some }\lambda\in\mathcal{A}_{i,k}\}.
\]
By \eqref{3.18} with
\eqref{3.21}, we obtain
\begin{equation}\label{3.22}
 \#I_k\ge2
 \qquad(k\ge1).
\end{equation}

We next show that $m\geq 2$ forces $I_1\cap I_2=\varnothing$. Suppose that $i\in I_1\cap I_2$. By the definition of $I_k$, we can choose
\[
 \lambda=\rho z\in\mathcal A_{i,1},
 \qquad
 \eta=\rho^2z'\in\mathcal A_{i,2},
 \qquad
 z,z'\in\ell_i+\mathbb Z^3,
\]
such that
\[
\langle W_{i,1},e_{\lambda}\rangle \ne0,
 \qquad
\langle W_{i,2},e_{\eta}\rangle \ne0.
\]
If \(\lambda=\eta\), then \(z=\rho z'\). Since \(z'\) has a nonzero rational coordinate and \(z\) has rational coordinates, this would imply \(\rho\in\mathbb Q\), contrary to the minimality of \(m\ge2\). Thus \(\lambda\ne\eta\). By orthogonality and \eqref{2.4}, we have \(\lambda-\eta\in\rho^jB_h\) for some \(j\ge1\) and \(h\in\{1,2,3\}\). Thus
\begin{equation}\label{3.23}
 \rho P_hz-\rho^2P_hz'=\rho^jw,
 \qquad w\in H^2.
\end{equation}

We first show that both \(P_hz\) and \(P_hz'\) are nonzero. If \(h\ne i\), then \eqref{3.7} gives \(z,z'\in\ell_i+\mathbb Z^3\subset B_h\), so both projections belong to \(H^2\). If \(h=i\), the choice of \(\lambda,\eta\) and \eqref{3.17} give
\[
\lambda\notin\rho^jB_i,\qquad \eta\notin\rho^jB_i.
\]
If \(P_i z'=0\), then \eqref{3.23} gives \(P_i\lambda=\rho^jw\), contrary to the first exclusion. If \(P_i z=0\), then \(P_i\eta=-\rho^jw\), contrary to the second, since \(-w\in H^2\).

Write \(j-1=am+b\), where \(0\le b<m\). Dividing \eqref{3.23} by \(\rho\) and collecting all terms on one side gives
\[
P_hz-\rho P_hz'-(\rho^m)^a w\,\rho^b=0.
\]
The vector coefficients are rational. If \(b=0\), the coefficient of \(\rho\) is \(-P_hz'\), so \(P_hz'=0\) by \eqref{2.8}. If \(1\le b<m\), the coefficient of \(1\) is \(P_hz\), so \(P_hz=0\). Both cases contradict the fact that \(P_hz\) and \(P_hz'\) are nonzero. Hence \(I_1\cap I_2=\varnothing\).

On the other hand, \eqref{3.22} gives
\[
 4\le\#I_1+\#I_2=\#(I_1\cup I_2)\le3,
\]
a contradiction. Hence $m=1$, and therefore $\rho=2p/q$ with $\gcd(2p,q)=1$.
\end{proof}

\section{Denominator exponents and Fourier estimates}\label{sec4}
In this section we use denominator estimates and logarithmic decay of \(\widehat{\mu}_{\rho,D}\) to give sufficient conditions for \(\sum_{\lambda\in S}|\langle W_{i,k},e_\lambda\rangle|^2\) to tend to zero as \(k\) tends to infinity, where \(S\) is an orthogonal set. Assume that \(\mu_{\rho,D}\) is spectral and write \(\rho=2p/q\) in lowest terms as in Proposition \ref{pro3.4}. We consider the case \(q>1\) and set
\begin{equation}\label{4.1}
 \G=\frac12\Z[1/q]=\frac{1}{2}\left\{\frac{z}{q^s}:z\in\mathbb{Z},s\geq 1\right\},\quad a=\nu_2(2p),\quad
 \theta=\frac{\log q}{\log(2p)}\in(0,1).
\end{equation}
Here $\nu_2(x)$ denotes the $2$-adic valuation of a nonzero rational number $x$. Since $1<q<2p$ and $\gcd(2p,q)=1$, the integer $q$ is odd. We also have
\begin{equation}\label{4.2}
 1-\theta=\frac{\log\rho}{\log(2p)},\qquad
 \log_{2p}R=(1-\theta)\log_\rho R.
\end{equation}
In this rational setting, \eqref{3.12} gives
\begin{equation}\label{4.3}
 \mathcal A_{r,k}\subset\frac{\rho^k}{2}\Z^3\subset\G^3.
\end{equation}

For $x\in\Z[1/2,1/q]=\left\{\frac{z}{2^uq^v}:z\in\mathbb{Z},u,v\geq 1\right\}$, define its \emph{$q$-denominator exponent} by
\begin{equation}\label{4.4}
 \dq(x)=\min\{h\in\Z_{\ge0}:q^hx\in\Z[1/2]\}.
\end{equation}
For a vector \(x=(x_1,\ldots,x_n)\in\mathbb{Z}[1/2,1/q]^{n}\), set \(\dq(x)=\max_{1\le j\le n}\dq(x_j)\). If $x\in\mathbb{G}^n$, the reduced denominator of each coordinate contains at most one factor of \(2\). Hence
\begin{equation}\label{4.5}
2q^{\dq(x)}x\in\mathbb Z^n \qquad (x\in\mathbb G^n).
\end{equation}

The following elementary properties describe the behavior of the $q$-denominator exponent under addition and relate zero levels to $2$-adic valuations.

\newpage
\begin{lemma}\label{lem4.1}
\leavevmode
\begin{enumerate}
\item[\upshape(i)] For $x,y\in\Z[1/2,1/q]$,
\[
 \dq(x\pm y)\le\max\{\dq(x),\dq(y)\},\qquad \dq(x/2)=\dq(x).
\]
The inequality is an equality whenever \(\operatorname{den}_q(x)\ne\operatorname{den}_q(y)\).
\item[\upshape(ii)] If \(x\in\rho^jH\) for some \(j\ge1\), then \(\nu_2(x)=aj-1\) and \(\dq(x)\leq j\). In particular, \(j\) is uniquely determined by \(x\).
\end{enumerate}
\end{lemma}
\begin{proof}
The two displayed relations in (i) follow directly from \eqref{4.4}. For the equality claim, assume by symmetry that \(\operatorname{den}_q(x)>\operatorname{den}_q(y)\), and put \(h=\max\{\operatorname{den}_q(x\pm y),\operatorname{den}_q(y)\}\). By \eqref{4.4}, both \(q^h(x\pm y)\) and \(q^hy\) belong to \(\mathbb Z[1/2]\). Hence
\[
q^hx=q^h(x\pm y)\mp q^hy\in\mathbb Z[1/2],
\]
so \(\dq(x)\le h\). Since \(h\ge\dq(x)>\dq(y)\), we have \(h=\dq(x\pm y)\). Combining this with the upper bound already proved gives \(\dq(x\pm y)=\dq(x)\).

For (ii), write \(x=\rho^j\tfrac{o}{2}\) with \(o\) an odd integer. Since \(\nu_2(\rho)=a\), we have
\[
\nu_2(x)=aj-1,\qquad q^jx=\frac{(2p)^{j}o}{2}\in\mathbb{Z}[1/2].
\]
The first identity determines \(j\) uniquely, and the second gives \(\dq(x)\le j\) by \eqref{4.4}.
\end{proof}

The following estimates will control the Fourier tail factors in the coefficient sums when $q>1$.

\begin{lemma}\label{lem4.2}
Suppose that $q>1$. There exist $C,\beta>0$ such that, for every $\xi\in\R^3$ and $t\in\R$,
\begin{equation}\label{4.6}
 \begin{split}
 |\widehat{\mu}_{\rho,D}(\xi)|^2&\le C[\log(2+\|\xi\|_\infty)]^{-\beta},\\
 |\widehat{\mu}_{\rho,2}(t)|^2&\le C[\log(2+|t|)]^{-\beta}.
 \end{split}
\end{equation}
\end{lemma}
\begin{proof}
For any $i\in\{1,2,3\}$, the Cauchy--Schwarz inequality gives
\[
|m_D(x)|^2\leq\frac18\left(|1+e^{-2\pi ix_i}|^2+4\right)
=1-\frac12\sin^2(\pi x_i).
\]
For $t\in\mathbb R$, define
\[
F(t)=\prod_{j\geq1}\left(1-\frac12\sin^2(\pi\rho^{-j}t)\right).
\]
By \eqref{2.2} and the estimate, we have $|\widehat{\mu}_{\rho,D}(\xi)|^2\leq F(\xi_i)$ for each $i=1,2,3$. Choosing $i$ such that $|\xi_i|=\|\xi\|_\infty$ and using \eqref{2.7}, we obtain
\[
|\widehat{\mu}_{\rho,D}(\xi)|^2\leq F(\|\xi\|_\infty),
\qquad |\widehat{\mu}_{\rho,2}(t)|^2 =\prod_{j\geq1}\cos^2(\pi\rho^{-j}t)\leq F(t).
\]
Thus it suffices to show that $F(t)\leq C[\log(2+|t|)]^{-\beta}$ for some $C,\beta>0$.

Set
\[
 r=\rho^{-1}=\frac{q}{2p}\in(0,1),\qquad
 \theta=\frac{\log q}{\log(2p)}\in(0,1),\qquad
 \epsilon=\frac{1}{4(2p+q)}.
\]
For $u\ge2$, set $L=\lceil\log_{2p}(2u)\rceil$. We first show that there is at least one $j\in\{0,\dots,L\}$ for which
\[
 \dist(r^ju,\Z)\ge\epsilon.
\]
Otherwise choose nearest integers $m_j$ with $|r^ju-m_j|<\epsilon$. For $0\le j<L$,
\[
 |(2p)m_{j+1}-qm_j|<(2p+q)\epsilon<1.
\]
Both $(2p)m_{j+1}$ and $qm_j$ are integers, so $(2p)m_{j+1}=qm_j$. From $\gcd(2p,q)=1$ we get $2p\mid m_j$, and iterating $L$ times gives $(2p)^L\mid m_0$. But
\[
 0<u-\epsilon<m_0<u+\epsilon<2u\le(2p)^L,
\]
so $m_0$ is a positive multiple of $(2p)^L$ strictly smaller than $(2p)^L$, a contradiction.

After selecting such a $j$, set $u'=r^{j+1}u$. The upper bound is $u'\le ru$, since $0<r<1$ and $j\ge0$. For the lower bound, use $2u\le(2p)^L\le4pu$ and $q=(2p)^\theta<2p$ to obtain
\begin{equation}\label{4.7}
 u'=\frac{q^{j+1}}{(2p)^{j+1}}u\ge\frac{q^{L+1}u}{(2p)^{L+1}}\ge\frac{(2p)^{\theta(L+1)}}{2(2p)^2}
       \ge\frac{(2u)^\theta q}{2(2p)^2}=c_0u^\theta,
\end{equation}
where $c_0=\frac{2^{\theta-1}q}{(2p)^2}\in(0,1)$. Hence
\begin{equation}\label{4.8}
 c_0u^\theta\le u'\le ru.
\end{equation}
For sufficiently large $|t|$, start with $u_0=|t|/\rho\ge2$. Whenever \(u_m\geq2\), select $j_m$ as above and let $u_{m+1}=r^{j_m+1}u_m$. Let \(K\) be the least positive integer such that \(u_K<2\). Such a $K$ exists since \(u_m\leq r^mu_0\). The lower bound in \eqref{4.8}, with $B=-\log c_0/(1-\theta)>0$, gives
\[
 \log u_K+B\ge\theta^K(\log u_0+B).
\]
Since $u_K<2$ and $\log\theta<0$,
\[
 K>
 \frac{\log(\log u_0+B)-\log(\log2+B)}{-\log\theta}.
\]
Consequently, there exist constants $c_1>0, c_2$ such that
\begin{equation}\label{4.9}
 K\ge c_1\log\log(2+|t|)-c_2.
\end{equation}

For each \(0\leq m<K\), we have $\dist(r^{j_m}u_m,\Z)\ge\epsilon$. Since $u_0=r|t|$ and $u_{m+1}=r(r^{j_m}u_m)$, these $K$ values correspond to $K$ distinct factors of $F(t)$. As the distance to the nearest integer is at most $1/2$, each selected factor is at most
\[
 \kappa=1-\tfrac12\sin^2(\pi\epsilon)\in(0,1).
\]
All other factors are at most $1$. Hence
\[
 F(t)\le\kappa^K
 \le\kappa^{-c_2}[\log(2+|t|)]^{c_1\log\kappa}
 \le C[\log(2+|t|)]^{-\beta},
\]
where $\beta=-c_1\log\kappa>0$. Increasing $C$ covers bounded $t$.
\end{proof}

Let \(0\in S\subset\G^3\) be an orthogonal set for \(\mu_{\rho,D}\). Since \(\widehat{\mu}_{\rho,D}\) is continuous and \(\widehat{\mu}_{\rho,D}(0)=\mu_{\rho,D}(\R^3)>0\), there exists $\epsilon_0>0$ such that $\widehat{\mu}_{\rho,D}(\xi)\ne0$ whenever $\|\xi\|_\infty<\epsilon_0$. For distinct elements $\lambda,\lambda'\in S$, orthogonality gives $\widehat{\mu}_{\rho,D}(\lambda-\lambda')=0$, so $\|\lambda-\lambda'\|_\infty\ge\epsilon_0$. Thus $S$ is uniformly discrete.

For $R\ge 1$, the set $S_R=S\cap [-R,R]^3$ is finite and contains $0$. Define
\[
 H_S(R)=\max_{\lambda\in S_R}\dq(\lambda),\quad R\ge1.
\]
By \eqref{2.4}, every nonzero difference \(\lambda-\lambda'\) of elements of \(S\) belongs to \(\rho^j B_i\) for some \(j\ge1\) and \(i\in\{1,2,3\}\). Set
\[
 d(\lambda,\lambda')=
 \min\{j\ge1:\lambda-\lambda'\in\rho^jB_i\text{ for some }i\}.
\]
Let $D_S(R)$ be the maximum of $d(\lambda,\lambda')$ over distinct $\lambda,\lambda'\in S_R$, and set it equal to $0$ if $S_R=\{0\}$. The next lemma bounds \(D_S(R)\) in terms of \(R\) and \(H_S(R)\).

\begin{lemma}\label{lem4.3}
For every $R\ge1$,
\begin{equation}\label{4.10}
 D_S(R)\le\log_{2p}(4R)+\theta H_S(R).
\end{equation}
\end{lemma}
\begin{proof}
For $\lambda,\lambda'\in S_R$, suppose $\lambda-\lambda'\in\rho^jB_i$. Then
\[
 \lambda_i-\lambda_i'=\frac{(2p)^jo}{2q^j},\qquad o\text{ odd}.
\]
Set $h=H_S(R)$. By \eqref{4.5}, $A=2q^h(\lambda_i-\lambda_i')$ is a nonzero integer and $|A|\le4q^hR$. The equality $q^jA=(2p)^joq^h$, together with $\gcd(2p,q)=1$, implies $(2p)^j\mid A$. Therefore
\[
 (2p)^j\le|A|\le4q^hR,
 \qquad j\le\log_{2p}(4R)+\theta h.
\]
Taking \(j=d(\lambda,\lambda')\) and then maximizing over all distinct \(\lambda,\lambda'\in S_R\) gives \eqref{4.10}. If \(S_R=\{0\}\), the bound follows from \(D_S(R)=0\).
\end{proof}

The following proposition converts a growth bound for $D_S(R)$ into decay of the coefficient sums. Its proof combines Lemma~\ref{lem4.2} with Bessel's inequality for truncated exponentials.

\begin{proposition}\label{pro4.4}
Let $0\in S\subset\G^3$ be an orthogonal set. Suppose that for some $\delta\in(0,1)$ and $C_0$, for all sufficiently large $R$,
\begin{equation}\label{4.11}
 D_S(R)\le(1-\delta)\log_\rho R+C_0.
\end{equation}
Then, for $i=1,2,3$,
\[
\lim_{k\to\infty}\sum_{\lambda\in S}|\langle W_{i,k},e_\lambda\rangle|^2=0.
\]
\end{proposition}
\begin{proof}
Choose $C_0\ge0$ large enough that \eqref{4.11} holds for all $R\ge1$. Let $\beta>0$ be as in Lemma~\ref{lem4.2}, and choose $b>1$ such that $b\beta>1$. Put
\[
 R_m=e^{m^b},\qquad
 N_m=\left\lceil(1-\delta)\log_\rho R_m+C_0\right\rceil,
 \qquad m\ge1.
\]
Since $D_S(R_m)\leq N_m$, for any distinct $\lambda,\lambda'\in S_{R_m}$, at least one of the first $N_m$ mask factors in \eqref{3.6} vanishes. Hence the family $\{e_\lambda^{(N_m)}:\lambda\in S_{R_m}\}$ is orthonormal.

Fix $i,k$ and write $W=W_{i,k}$ and
\[
 Q_m(k)=\sum_{\lambda\in S_{R_m}}|\langle W,e_\lambda\rangle|^2.
\]
Since $S_{R_m}\subseteq S_{R_{m+1}}$, Bessel's inequality and $\|W\|_2=1$ give
\[
 0\le Q_m(k)\le Q_{m+1}(k)\le1.
\]

If $N_m<k$, then $Q_m(k)=0$. Indeed, for $\lambda\ne0$ the zero relation with $0\in S_{R_m}$ supplies a factor at some $j\le N_m<k$; it remains zero in \eqref{3.11}. The element $0$ contributes zero by \eqref{3.10}.

Suppose that $N=N_{m+1}\ge k$. Then $W\in\cH_N$, so \eqref{3.5} gives
\[
 \langle W,e_\lambda\rangle
 =\langle W,e_\lambda^{(N)}\rangle\widehat{\mu}_{\rho,D}(\rho^{-N}\lambda).
\]
For $\lambda\in S_{R_{m+1}}\setminus S_{R_m}$, we have $\log\|\lambda\|_\infty>m^b$. The definition of $N=N_{m+1}$ gives
\[
 \begin{aligned}
 \log\|\rho^{-N}\lambda\|_\infty
 &=\log\|\lambda\|_\infty-N\log\rho\\
 &\ge m^b-(1-\delta)(m+1)^b-C,
 \end{aligned}
\]
where $C=(C_0+1)\log\rho$. Since $b>0$, we have
\[
\lim_{m\to\infty}
\frac{m^b-(1-\delta)(m+1)^b-C}{m^b}
=\delta.
\]
As \(\delta>0\), we may choose an integer $m_0\ge1$, independent of $k$, such that
\begin{equation}\label{4.12}
 \log\|\rho^{-N}\lambda\|_\infty
 \ge\frac{\delta}{2}m^b
 \qquad
 \bigl(m\ge m_0,\ \lambda\in S_{R_{m+1}}\setminus S_{R_m}\bigr).
\end{equation}
Lemma~\ref{lem4.2} therefore gives, uniformly for these $\lambda$ and $m\ge m_0$,
\begin{equation}\label{4.13}
 |\widehat{\mu}_{\rho,D}(\rho^{-N}\lambda)|^2
 \le\epsilon_m:=C'm^{-b\beta},\qquad \sum_{m\ge1}\epsilon_m<\infty.
\end{equation}

At the same $N$, the family $\{e_\lambda^{(N)}:\lambda\in S_{R_{m+1}}\}$ is orthonormal. Bessel's inequality gives
\[
 \begin{aligned}
 \sum_{\lambda\in S_{R_{m+1}}\setminus S_{R_m}}|\langle W,e_\lambda^{(N)}\rangle|^2
 &\le1-\sum_{\lambda\in S_{R_m}}|\langle W,e_\lambda^{(N)}\rangle|^2\\
 &\le1-Q_m(k).
 \end{aligned}
\]
The last inequality follows from \eqref{3.5} and $|\widehat{\mu}_{\rho,D}|\le1$. Combining these estimates, for $m\ge m_0$ and $N_{m+1}\ge k$, we obtain
\begin{equation}\label{4.14}
 \begin{aligned}
 Q_{m+1}(k)-Q_m(k)
 &=\sum_{\lambda\in S_{R_{m+1}}\setminus S_{R_m}}
       |\langle W,e_\lambda^{(N)}\rangle|^2
       |\widehat{\mu}_{\rho,D}(\rho^{-N}\lambda)|^2\\
 &\le\epsilon_m(1-Q_m(k))\le\epsilon_m.
 \end{aligned}
\end{equation}
For sufficiently large $k$, set $t(k)=\max\{m:N_m<k\}$. The nondecreasing sequence $N_m$ tends to infinity. For any fixed $m$, $k>N_m$ implies $t(k)\ge m$, and hence
\[
 t(k)\to\infty,\qquad N_{t(k)}<k\le N_{t(k)+1},
 \qquad Q_{t(k)}(k)=0.
\]
Take $k$ large enough that $t(k)\ge m_0$. For every $m\ge t(k)$, we have $N_{m+1}\ge k$, so \eqref{4.14} applies. For any $M>t(k)$, summing gives
\[
 \begin{aligned}
 Q_M(k)
 &=Q_{t(k)}(k)+\sum_{m=t(k)}^{M-1}\bigl(Q_{m+1}(k)-Q_m(k)\bigr)\\
 &\le\sum_{m=t(k)}^{M-1}\epsilon_m.
 \end{aligned}
\]

First let $M\to\infty$ with $k$ fixed. Since $S_{R_M}$ increases to $S$,
\[
 \sum_{\lambda\in S}|\langle W_{i,k},e_\lambda\rangle|^2
 =\lim_{M\to\infty}Q_M(k)
 \le\sum_{m\ge t(k)}\epsilon_m.
\]
Finally let $k\to\infty$. Since $t(k)\to\infty$ and $\sum_m\epsilon_m<\infty$, the right side tends to zero.
\end{proof}

Combining Lemma~\ref{lem4.3} with Proposition~\ref{pro4.4} gives two sufficient conditions stated directly in terms of $H_S(R)$; both will be used below.

\begin{corollary}\label{cor4.5}
Let $0\in S\subset\G^3$ be an orthogonal set. Suppose that one of the following bounds holds for all sufficiently large \(R\), with \(C\) independent of \(R\):
\begin{equation}\label{4.15}
 H_S(R)\le\alpha\log_\rho(2+R)+C,\qquad 0\le\alpha<1,
\end{equation}
\begin{equation}\label{4.16}
 H_S(R)\le\log_{2p}(2+R)+C.
\end{equation}
Then the conclusion of Proposition~\ref{pro4.4} holds. The corresponding values of $\delta$ are $(1-\alpha)\theta$ and $\theta^2$, respectively.
\end{corollary}
\begin{proof}
By \eqref{4.10} and $\log_{2p}(R)=(1-\theta)\log_{\rho}R$,
\[
 D_S(R)\le(1-\theta)\log_\rho R+\theta H_S(R)+\log_{2p}4.
\]
For $R\ge1$, we have $0<\log_\rho(2+R)-\log_\rho R\leq \log_\rho3$. Under \eqref{4.15}, substitution therefore gives
\[
 D_S(R)\le[1-\theta+\alpha\theta]\log_\rho R+C'
 =[1-(1-\alpha)\theta]\log_\rho R+C',
\]
where $C'=\theta\log_{\rho}3+\theta C+\log_{2p}4$. Condition~\eqref{4.16} is the special case $\alpha=1-\theta$ by $\log_{2p}(R)=(1-\theta)\log_{\rho}R$, giving $1-\delta=1-\theta^2$. Both values of $\delta$ lie in $(0,1)$.
\end{proof}

\section{Projected lattice cover and coefficient decay}
\label{sec5}
To estimate the coefficient sums over \(\mathcal A\) in Proposition \ref{pro3.3}, we group the frequencies according to their projections. We first show that \(\mathcal A\) can be partitioned into three subsets whose images under \(P_1,P_2,P_3\), respectively, lie in a common lattice in \(\mathbb R^2\). For \(q>1\), we then show that the sum of \(\lvert\langle W_{i,k},e_\lambda\rangle\rvert^2\) over the \(i\)th subset tends to zero as \(k\) tends to infinity.

\begin{proposition}\label{pro5.1}
For a spectrum $\Lambda$ containing $0$, there is an integer $M\ge1$ such that
\begin{equation}\label{5.1}
 \mathcal A\subset\bigcup_{i=1}^3P_i^{-1}\bigl((2q^M)^{-1}\Z^2\bigr).
\end{equation}
Thus each $\lambda\in\mathcal A$ has at least one projection in the displayed fixed lattice; the index $i$ may depend on $\lambda$.
\end{proposition}
\begin{proof}
We may assume that \(\mathcal A\) contains four points \(\eta_1,\ldots,\eta_4\) such that
\[
P_i\eta_r\ne P_i\eta_s
\qquad(1\le r<s\le4,\ i=1,2,3).
\]
Indeed, if no such four points exist, choose points of \(\mathcal A\) with pairwise distinct images under each \(P_i\) until no further point can be added. Denote the chosen points by \(\eta_1,\ldots,\eta_r\), where \(r\le3\). Then for every \(\lambda\in\mathcal A\), there are indices \(i\) and \(s\) such that \(P_i\lambda=P_i\eta_s\). Since the finitely many vectors \(P_i\eta_s\) belong to \(\mathbb G^2\), they lie in \((2q^M)^{-1}\mathbb Z^2\) for some common integer \(M\ge1\). This proves the assertion in this case.

Fix four points satisfying the displayed condition and set \(F=\{\eta_1,\ldots,\eta_4\}\). Choose an integer \(M_0\ge0\) such that
\[
2q^{M_0}P_i\eta\in\mathbb Z^2
\qquad(\eta\in F,\ i=1,2,3).
\]

Choose an integer \(M\ge\max\{1,M_0\}\) so large that
\[
(2p)^{M+1}>
\max_{\substack{\eta,\zeta\in F,\ \eta\ne\zeta\\1\le i\le3}}
\bigl\|2q^{M_0}P_i(\zeta-\eta)\bigr\|_\infty .
\]
Fix \(\lambda\in\mathcal A\setminus F\). For each \(\eta\in F\), orthogonality gives \(\lambda-\eta\in\rho^{j_\eta}B_{i_\eta}\) for some \(j_\eta\ge1\) and \(i_\eta\in\{1,2,3\}\). Since there are four reference points and only three zero families, two distinct points \(\eta,\zeta\in F\) have the same index \(i\). Write
\[
P_i(\lambda-\eta)=\frac{\rho^s}{2}u,\qquad
P_i(\lambda-\zeta)=\frac{\rho^t}{2}v,\qquad s\le t,
\]
where \(u,v\in(2\mathbb Z+1)^2\).

Set \(A=2q^{M_0}P_i(\zeta-\eta)\). By the choice of \(F\), \(P_i\eta\ne P_i\zeta\), so \(A\in\mathbb Z^2\setminus\{0\}\). Subtracting the two identities above and using \(\rho=2p/q\), we obtain
\[
q^t A=(2p)^s q^{M_0+t-s}u-(2p)^t q^{M_0}v.
\]
As \(\gcd(2p,q)=1\), each coordinate of \(A\) is divisible by \((2p)^s\). At least one coordinate is nonzero, and hence
\[
(2p)^s\le\|A\|_\infty<(2p)^{M+1}.
\]
Thus \(s\le M\). Using the relation between \(\lambda\) and \(\eta\) at level \(s\), we conclude that
\[
2q^MP_i\lambda=2q^MP_i\eta+(2p)^s q^{M-s}u\in\mathbb Z^2.
\]
The same lattice condition already holds for every point of \(F\), since \(M\ge M_0\). This proves the assertion.
\end{proof}

We next show that, when \(q>1\), the lattice condition in \eqref{5.1} for a fixed projection \(P_i\) yields decay of the coefficient sum for the corresponding function \(W_{i,k}\).

\begin{proposition}\label{pro5.2}
Let $0\in S\subset\G^3$ be an orthogonal set. Suppose that for a fixed $i\in\{1,2,3\}$ and an integer $M\ge0$,
\begin{equation}\label{5.2}
 P_iS\subset(2q^M)^{-1}\Z^2.
\end{equation}
If $q>1$, then
\[
\lim_{k\to\infty}\sum_{\lambda\in S}|\langle W_{i,k},e_\lambda\rangle|^2=0.
\]
\end{proposition}
\begin{proof}
By cyclic symmetry it suffices to consider $i=3$. By \eqref{3.9} and \eqref{3.11}, $\langle W_{3,k},e_\lambda\rangle=0$ for $\lambda=0$ or $\lambda\in\bigcup_{j\ge1}\rho^jB_3$. It therefore suffices to sum over
\[
 S^*=S\setminus\left(\{0\}\cup\bigcup_{j\ge1}\rho^jB_3\right).
\]

For $\lambda\in S^*$, write $R=\|\lambda\|_\infty$ and set
\[
 \ell=\tfrac12(\lambda_1-\lambda_2+\lambda_3),\qquad
 r=\tfrac12(-\lambda_1+\lambda_2+\lambda_3),\qquad
 c=\lambda_3-\lambda_1-\lambda_2.
\]
Then
\begin{equation}\label{5.3}
 \lambda=(\ell-c/2,r-c/2,\ell+r),\qquad P_3\lambda=(\ell+r,r-\ell).
\end{equation}
By $P_3\lambda\in(2q^M)^{-1}\Z^2$, \eqref{5.3}, and Lemma~\ref{lem4.1}(i), we obtain
\begin{equation}\label{5.4}
 \ell,r\in(4q^M)^{-1}\Z,\qquad \dq(\lambda)\le\max\{M,\dq(c)\}.
\end{equation}
Only the denominator of $c$ remains to be controlled.

For $\ell r\ne0$, we first establish the upper bound on $\dq(\lambda)$ needed to apply Corollary~\ref{cor4.5}. By orthogonality to $0$ and \eqref{2.4}, $\lambda\in\rho^jB_h$ for some $h=1$ or $2$. Set $s=\ell$ if $h=1$ and $s=r$ if $h=2$. By \eqref{5.3} and the symmetry $H=-H$, the condition $\lambda\in\rho^j B_h$ is equivalent to \(s-\frac c2\in\rho^j H\ \text{and}\ s+\frac c2\in\rho^j H.\) Taking their sum and difference yields
\[
 2s=\rho^j z,\ z\in\Z,\qquad \text{and} \qquad c\in\rho^j\Z.
\]
Thus $\dq(c)\le j$. Since $\ell,r\in(4q^{M})^{-1}\Z$ and $\ell r\ne 0$, $A=4q^Ms$ is a nonzero integer and $q^j A=2q^M(2p)^jz$. By $\gcd(2p,q)=1$, $(2p)^j\mid A$, so $(2p)^j\le |A|\le6q^M R$. Since $\dq(c)\leq j$ and $M$ is fixed, \eqref{5.4} gives
\[
\dq(\lambda)\leq \max\{M,\dq(c)\}\leq \max\{M,j\}\leq \log_{2p}(2+R)+C,
\]
where $C$ is independent of $\lambda$.
Applying Corollary~\ref{cor4.5} to these frequencies together with $0$ proves decay off the two planes $\ell=0$ and $r=0$.

The preceding estimate for $j$ requires $s\ne0$, which may fail on the planes $\ell=0$ and $r=0$. By symmetry under interchange of the first two coordinates, which preserves $\mu_{\rho,D}$, $W_{3,k}$ and the lattice condition \eqref{5.2}, it suffices to consider $\ell=0$. On this plane, set $t=-c/2$, so $\lambda=(t,t+r,r)$. For $b=0,1$, let $m_b(u)=\tfrac{1+(-1)^b e^{-2\pi iu}}{2}$. Then
\begin{equation}\label{5.5}
 \frac14\sum_{d\in D}\varepsilon_3(d)^b
 e^{-2\pi i\langle(t,t+r,r),d\rangle}=m_b(t)m_0(r)
\end{equation}
shows that a sign changes only the $t$-factor. In particular,
\begin{equation}\label{5.6}
 \widehat{\mu}_{\rho,D}(\lambda)=\widehat{\mu}_{\rho,2}(t)\widehat{\mu}_{\rho,2}(r),\qquad
 \langle W_{3,k},e_\lambda\rangle=\widehat{\mu}_{\rho,2}(r)\,m_1(\rho^{-k}t)
               \prod_{j\ne k,\,j\ge1}m_0(\rho^{-j}t).
\end{equation}

For $\lambda\in S^*$ on this plane, $P_3\lambda=(r,r)$ and $\lambda\notin\bigcup_{j\ge1}\rho^jB_3$, so $\widehat{\mu}_{\rho,2}(r)\ne0$ by \eqref{2.7}. Orthogonality to $0$ now forces $\widehat{\mu}_{\rho,2}(t)=0$. By \eqref{2.7} and Lemma~\ref{lem4.1}, there is a unique $j=j(c)\ge1$ such that
\begin{equation}\label{5.7}
 c=\rho^j o\quad(o\text{ odd}),\qquad \nu_2(c)=aj,\qquad \dq(c)\le j.
\end{equation}
Thus $\langle W_{3,k},e_\lambda\rangle=0$ unless $k=j(c)$, since otherwise the zero factor at $j(c)$ is still present in \eqref{5.6}.

If $\dq(c)\le j(c)/2$, then $R\ge |t|=|c|/2\ge\rho^{j(c)}/2$ and \eqref{5.4} give $\dq(\lambda)\le\tfrac12\log_\rho(2+R)+C$. For this subset together with $0$, Corollary~\ref{cor4.5} applies with $\alpha=1/2$ in \eqref{4.15}. At level $k$ the only frequencies on the plane still to be estimated are therefore
\[
 T_k=\{\lambda\in S^*: \ell=0,\ j(c)=k,\ \dq(c)>k/2\}.
\]

We claim that whenever $h>2k$, the families $\{W_{3,k}e_\lambda:\lambda\in T_k\}$ and $\{W_{3,h}e_{\lambda'}:\lambda'\in T_h\}$ are orthogonal in $L^2(\mu_{\rho,D})$.
To see this, take any $\lambda\in T_k$ and $\lambda'\in T_h$. Writing $c,c'$ for their respective coordinates, we have $\dq(c')>h/2>k\ge\dq(c)$ and $\nu_2(c')=ah>ak=\nu_2(c)$. Consequently,
\begin{equation}\label{5.8}
 \dq(c'-c)=\dq(c')>k,\qquad \nu_2(c'-c)=ak .
\end{equation}
If $\widehat{\mu}_{\rho,2}(t'-t)=0$, then \eqref{2.7} would give $c'-c=\rho^s o$ for some $s\ge1$ and odd $o$. Its $2$-adic valuation forces $s=k$, but then $\dq(c'-c)\le k$, contrary to \eqref{5.8}. Hence $\widehat{\mu}_{\rho,2}(t'-t)\ne0$.
Applying \eqref{5.6} to the difference gives
\[
 0=\widehat{\mu}_{\rho,D}(\lambda'-\lambda)
   =\widehat{\mu}_{\rho,2}(t'-t)\widehat{\mu}_{\rho,2}(r'-r).
\]
Thus $\widehat{\mu}_{\rho,2}(r'-r)=0$. Set $b_k=b_h=1$ and $b_j=0$ for $j\notin\{k,h\}$. Since $W_{3,k}W_{3,h}\in\mathcal H_h$, applying \eqref{3.5} with $N=h$ and using \eqref{3.4}, \eqref{5.5} and \eqref{5.6}, we obtain
\begin{equation}\label{5.9}
\langle W_{3,k}e_\lambda,W_{3,h}e_{\lambda'}\rangle
=\langle W_{3,k}W_{3,h},e_{\lambda'-\lambda}\rangle
=\widehat{\mu}_{\rho,2}(r'-r)\prod_{j\ge1}m_{b_j}\bigl(\rho^{-j}(t'-t)\bigr)=0.
\end{equation}

If $\sum_{\lambda\in T_k}|\langle W_{3,k},e_\lambda\rangle|^2$ did not tend to zero, there would be an $\varepsilon>0$ such that this sum is at least $\varepsilon$ for infinitely many $k$. For each such $k$, the set $T_k$ is nonempty. Choose a subsequence of these indices satisfying $k_{n+1}>2k_n$. The families $\{W_{3,k_n}e_\lambda:\lambda\in T_{k_n}\}$ for distinct $n$ are mutually orthogonal by the preceding argument. The members of each family are orthonormal as well, because $|W_{3,k_n}|=1$ and $S$ is orthogonal. Since $W_{3,k}$ is real, we have
\[
\langle W_{3,k},e_\lambda\rangle=\langle 1,W_{3,k}e_\lambda\rangle.
\]
Using Bessel's inequality for the constant function $1$ and the orthonormal family $\{W_{3,k_n}e_\lambda:\lambda\in T_{k_n},\ n\ge1\}$, for every $N$,
\[
 N\varepsilon\le
 \sum_{n=1}^N\sum_{\lambda\in T_{k_n}}
 |\langle 1,W_{3,k_n}e_\lambda\rangle|^2\le1.
\]
This is impossible once $N>1/\varepsilon$. Hence the coefficient sum tends to zero on $\ell=0$. Together with the off-plane estimate, this proves the proposition.
\end{proof}

\section{Proof of Theorem~\ref{thm1.1}}\label{sec6}

In this section, we complete the proof of Theorem~\ref{thm1.1}. We show that if $q>1$, then the coefficient sum in Proposition~\ref{pro3.3}(ii) tends to zero as $k$ tends to infinity, contradicting the uniform lower bound.

\begin{proof}[Proof of Theorem~\ref{thm1.1}]
By the reduction in Section~\ref{sec2}, it suffices to consider $\rho>1$. For necessity, suppose that $\mu_{\rho,D}$ is spectral, and let $\Lambda$ be a spectrum with $0\in\Lambda$. By Proposition~\ref{pro3.4},
\[
 \rho=\frac{2p}{q},\qquad p,q\in\N,\qquad \gcd(2p,q)=1.
\]
Assume, for a contradiction, that $q>1$. For $k\ge1$, set
\[
 \mathcal E_k=\sum_{r=1}^3\sum_{\lambda\in\mathcal A}|\langle W_{r,k},e_\lambda\rangle|^2,
\]
where $\mathcal A$ is defined in \eqref{3.12}. Proposition~\ref{pro3.3} gives $\mathcal E_k\ge1$ for every $k\ge1$.

By Proposition~\ref{pro5.1}, there is an integer $M\ge1$ and a disjoint partition
\[
 \mathcal A=\mathcal A^{(1)}\mathbin{\cup}
             \mathcal A^{(2)}\mathbin{\cup}\mathcal A^{(3)},
 \qquad P_i\mathcal A^{(i)}\subset(2q^M)^{-1}\Z^2.
\]
Each $\mathcal A^{(i)}\cup\{0\}$ is an orthogonal set in $\G^3$
satisfying the projected lattice condition. Proposition~\ref{pro5.2} therefore gives
\begin{equation}\label{6.1}
\lim_{k \to \infty} \sum_{\lambda\in\mathcal A^{(i)}}
 |\langle W_{i,k},e_\lambda\rangle|^2=0,
 \qquad i=1,2,3.
\end{equation}

By Lemma~\ref{lem3.2} and \eqref{3.11}, for any $\lambda\in\mathcal A$, the coefficient $\langle W_{r,k},e_\lambda\rangle$ can be nonzero only if $\lambda\in\mathcal A_{r,k}$. For each $i=1,2,3$, define
\begin{equation}\label{6.2}
 T_i=\{0\}\cup\bigcup_{\substack{j\ge1\\s\ne i}}
       (\mathcal A^{(i)}\cap\mathcal A_{s,j}).
\end{equation}
If $\lambda\in\mathcal A^{(i)}$ and $r\ne i$, a nonzero coefficient can occur only when $\lambda\in T_i$. Consequently,
\[
 \sum_{\lambda\in\mathcal A^{(i)}}|\langle W_{r,k},e_\lambda\rangle|^2
 \le\sum_{\lambda\in T_i}|\langle W_{r,k},e_\lambda\rangle|^2,
 \qquad r\ne i.
\]

Each $T_i$ is an orthogonal set in $\G^3$ containing $0$. For $\lambda\in T_i\setminus\{0\}$, choose $s\ne i$ and $j\ge1$ such that $\lambda\in\mathcal A^{(i)}\cap\mathcal A_{s,j}$. By \eqref{3.7}, $\ell_s+\Z^3\subset B_i$, and hence
\[
 P_i\lambda\in\rho^jH^2\cap(2q^M)^{-1}\Z^2.
\]
In particular,
\[
 \lambda_i=\frac{(2p)^jo}{2q^j},\quad o\text{ odd},\qquad
 A=2q^M\lambda_i\in\Z\setminus\{0\}.
\]
The identity $q^jA=(2p)^jq^Mo$ and $\gcd(2p,q)=1$ imply $(2p)^j\mid A$. Therefore
\[
 (2p)^j\le|A|\le2q^M\|\lambda\|_\infty,\qquad
 j\le\log_{2p}(2+\|\lambda\|_\infty)+C.
\]
Moreover, $\lambda\in\rho^j(\ell_s+\Z^3)$ gives $q^j\lambda\in\frac12\Z^3$, so $\dq(\lambda)\le j$. Taking the maximum over $\lambda\in T_i\cap[-R,R]^3$, we obtain
\[
 H_{T_i}(R)\le\log_{2p}(2+R)+C.
\]
Corollary~\ref{cor4.5}, with \eqref{4.16}, now yields
\begin{equation}\label{6.3}
\lim_{k\to\infty} \sum_{\lambda\in T_i}|\langle W_{r,k},e_\lambda\rangle|^2=0,\qquad r=1,2,3.
\end{equation}
For each $k\ge1$, the preceding bounds give
\[
\begin{aligned}
 0\le\mathcal E_k
 &\le\sum_{i=1}^3\bigg(
   \sum_{\lambda\in\mathcal A^{(i)}}|\langle W_{i,k},e_\lambda\rangle|^2
   +\sum_{\substack{1\le r\le3\\r\ne i}}
   \sum_{\lambda\in T_i}|\langle W_{r,k},e_\lambda\rangle|^2\bigg).
\end{aligned}
\]
By \eqref{6.1} and \eqref{6.3}, the right-hand side tends to zero as $k\to\infty$. Hence $\lim_{k \to \infty}\mathcal E_k=0$.
This contradicts $\mathcal E_k\ge1$ for every $k\ge1$. Hence $q=1$ and $\rho=2p\in2\N$.

For sufficiency, suppose that $\rho=2p$ for some $p\in\N$. Set
\[
 \mathcal L=p\{(0,0,0),(1,1,0),(1,0,1),(0,1,1)\}.
\]
The matrix $\big[\tfrac12 e^{2\pi i\langle(2p)^{-1}d,\ell\rangle}\big]_{d\in D,\,\ell\in\mathcal L}$ is unitary by direct calculation. Thus $(2pI_3,D,\mathcal L)$ is a Hadamard triple. The theorem of Dutkay, Haussermann and Lai \cite[Theorem~1.3]{DHL19} implies that $\mu_{2p,D}$ is spectral.
\end{proof}

\end{document}